\documentclass[12pt]{article}
\usepackage{hyperref}
\hypersetup{
colorlinks=true, 
breaklinks=true, 
citecolor=red,
urlcolor= blue, 
linkcolor= red, 
bookmarksopen=true, 
pdftitle={redaction}, 
pdfauthor={Salim Alloun}, 
}
\usepackage[overload]{textcase}
\usepackage[utf8]{inputenc}
\usepackage[T1]{fontenc}
\usepackage[a4paper,left=2cm,right=3cm,top=1cm,bottom=2cm]{geometry}
\usepackage{libertine}
\usepackage[pdftex]{graphicx}
\usepackage{amsmath}
\usepackage{amssymb}
\usepackage{amsbsy}
\usepackage{amsthm}
\usepackage{mathrsfs}
\usepackage{lmodern}
\usepackage{tikz}
\usetikzlibrary{arrows}
\usetikzlibrary{arrows.meta}
\usetikzlibrary{bending}
\usepackage[all]{xy}
\usepackage{tikz-cd}
\usepackage{dsfont}
\usepackage{enumitem}
\usepackage{stmaryrd}

\newtheorem{thm}{\tywr Theorem}
\newtheorem{prop}{\tywr Proposition}
\newtheorem{lem}{\tywr Lemma}
\newtheorem{defi}{\tywr Definition}

\newtheorem{cor}{\tywr Corollary}
\newtheorem{rmq}{\tywr Remark}

\newtheorem{exem}{\tywr Example}
\newcommand{\preu}[1]{\begin{proof}[\tywr Proof] \tywr #1  \end{proof}}

\newcommand{\C}{\mathbf C}
\newcommand{\Proj}{\mathbf{P}}

\newcommand{\Q}{\mathbf{Q}}
\newcommand{\Qb}{\overline\Q}
\newcommand{\Gal}{\mathrm{Gal}}
\newcommand{\Z}{\mathbf Z}

\newcommand{\demiplan}{\mathbf H}
\newcommand{\F}{\mathbf F}

\newcommand{\Hom}{\mathrm{Hom}}

\newcommand{\End}{\mathrm{End}}

\newcommand{\Stab}{\mathrm{Stab}}

\newcommand{\GL}{\mathrm{GL}}

\newcommand{\PSL}{\mathrm{PSL}}

\newcommand{\Coh}{\mathrm{H}}

\newcommand{\GQ}{\mathrm{G}_{\Q}}
\newcommand{\Aut}{\mathrm{Aut}}
\newcommand{\Out}{\mathrm{Out}}

\newcommand{\cat}[1]{\mathsf{#1}}
\newcommand{\adj}{\!-\!}

\newcommand{\GT}{\widehat{\cat{GT}}}
\newcommand{\Tr}{\mathrm{Tr}}

\usepackage[all]{xy}

\newcommand{\agit}{\curvearrowright}

\newcommand{\colimite}[1]{\underset{#1}{\mathrm{colim}} \ }
\newcommand{\limite}[1]{\underset{#1}{\mathrm{lim}} \ }
\newcommand{\tywr}{}

\newcommand{\Rep}{\cat{Rep}}
\newcommand{\Ger}{\cat{Germ}}
\newcommand{\fl}{\rightarrow}
\newcommand{\lfl}{\longrightarrow}

\newcommand{\Burn}{\mathrm{B}}
\newcommand{\Repring}{\mathrm{R}}

\begin{document}

\

\vspace{1cm}

\tywr

\begin{flushright}
20th December 26
\end{flushright}

\

\vspace{1cm}

\begin{center}{\huge \textbf{On computing endomorphisms of elliptic curves given as dessins d'enfants.}} \\[1cm] Salim Alloun \\ \end{center}

\textbf{Abstract.}\ \ Given a dessin d'enfant it is hard to access its associated algebro-geometric invariants. Our motivating problem is whether a genus $1$ dessin gives rise to a elliptic curve with complex multiplication (CM), a property of its isogeny class. Alongside the category of dessins, we introduce that of \textit{linear dessins}, together with a linearization functor relating them. We prove that the isogeny class of an elliptic curve underlying a given dessin depends only on the linearization of the latter. The linear dessins are precisely the finite-monodromy and finite-dimensional representations of $F_2$. We show their category to carry a faithful $\GQ\adj$action. We formulate both $\GQ\adj$actions, on the categories of dessins and linear dessins, in terms of ring automorphisms : of the Burnside ring one hand and of the finite-monodromy-representation ring of $F_2$ on the other hand, the former having a natural (non-injective) map to the latter. We derive a method for computing a family of endomorphisms of the elliptic curve underlying a given genus $1$ dessin. We then apply this method on some examples and we prove that the underlying elliptic curves are CM without using algebraic equations. The CM-endomorphisms we obtain are coming from correspondences involving higher genus curves over $\Proj^1\backslash\{0,1,\infty\}$.

\tableofcontents

\section{\tywr Introduction.}

A meromorphic function $\beta$ on a compact Riemann surface $S$ whose ramification points lie over $\{0,1,\infty\}$ is called a \textbf{Belyi function}. Such functions are studied because their monodromy determines the complex structure of $S$, also because they are determined by $\beta^{-1}([0,1])$ as a bipartite graph embedded in $S$, called \textbf{dessin d'enfant }( \cite{esquisse}, \cite{dessindenfants},\cite{leila}). Furthermore $S$ is biholomorphic to the complex points of a smooth projective curve $X/\Qb$, $\beta\in \Qb(X)$ and Belyi \cite{belyi} proved that all smooth curves over $\Qb$ have Belyi functions. In particular each genus $1$ dessin (d'enfant) induces an (isomorphism class of) elliptic curve $E/\Qb$. As mentioned in \cite{vovo} starting from the dessin it is a very difficult problem to determine for instance the algebraic number $j(E)$. We will be concerned with the following simpler problem of determining whether $E$ is CM, a property of $j(E)$ and actually only of the isogeny class of $E$. Automorphisms of the Belyi function are in particular automorphisms of $E$, therefore if $E\fl \Proj^1$ has an automorphism of order $4$ or $3$ fixing a point then $j(E)=0$ or $1728$ and in particular $E$ is CM \cite[Thm 10.3]{dessindenfants}, but in general the only automorphisms of $E$ are translations or the Weierstrass involution. In the following the dessin for $\beta$ is identified with $A$ the fibre $\beta^{-1}(\star)$ ( where $\star\in\Proj^1\backslash\{0,1,\infty\}$) endowed with the monodromy action of $F_2$ identified with $\pi_1(\Proj^1\backslash\{0,1,\infty\},\star)$. Call $V$ the linear representation of $F_2$ induced by $A$. We prove that

\begin{thm}{(\textbf{Cor.1})} The isogeny class of $E$ only depends on $V$.
\end{thm}

In general it is the jacobian of the curve that only depends on $V$. We call \textbf{linear dessins} the finite-dimensional finite-monodromy representations of $F_2$ (\textbf{def.4}). Their isomorphism classes form the $\Z\adj$basis of a ring $\mathrm{R}_{F_2}$, for which the product corresponds to tensor products of representations and the sum is compatible with sum of representations. The same can be done for dessins, giving the so-called Burnside ring of $F_2$, denoted $\Burn_{F_2}$. Recall that the short exact séquence for étale fundamental groups leads to a map $\GQ \fl \Out(\widehat{F_2})$. Since there is an action of $\Out(\widehat{F_2})$ on isomorphism classes of dessins (resp. linear dessins), the rings $\Burn_{F_2}$ and $\Repring_{F_2}$ are endowed with $\Out(\widehat{F_2})\adj$actions so that $\Burn_{F_2}\fl \Repring_{F_2}$ is $\Out(\widehat{F_2})\adj$equivariant. The restricted action of $\GQ$ is faithful \cite{leila}, and even though $\Burn_{F_2}\fl \Repring_{F_2}$ is non-injective (see \textbf{ex.1}) we prove that

\begin{thm}{(\textbf{Prop.14})} $\GQ$ acts faithfully on linear dessins.
\end{thm}

Finally coming back to our original problem we show how linear dessins and their endomorphisms are useful on some examples to compute endomorphisms of elliptic curves given by genus $1$ dessins. We do this with correspondences and their actions on $\Coh^1$. Still there are examples where our method fails (see \textbf{ex.8}). Indeed we only consider correspondences over $\Proj^1_{\Qb}\backslash\{0,1,\infty\}$ so there is no reason why in general they should capture all correspondences over $\Qb$.

To prove \textbf{thm.2} we are led to study the Tate modules of elliptic curves associated to genus $1$ dessins. In our context, it is important to have in mind that a choice of tangential basepoints lifts a sequence of inclusions from $\Out$ to $\Aut$ $$\GQ\hookrightarrow \GT\hookrightarrow \Aut(\widehat{F_2})$$ where the middle-term is the so-called Grothendieck-Teichmüller group whose elements satsify three relations, the third is called the \textbf{pentagonal relation}, see \cite{schnlochinvent}. In \cite{Bleher_2022} the authors' aim is to prove that we can define a non-abelian irreducible representation of a finite-index subgroup of the Grothendieck-Teichmüller group $\GT$ by extending the Tate module of a non-CM elliptic curve (actually it is true all the way up to finite-index subgroup of $\Aut(\widehat{F_2})$). We investigate what is relevant in considering $\GT_0$, namely the existence of a cyclotomic character needed when expressing Poincaré duality  and the invariance of the underlying curve of a dessin under the action of $\Aut(\Proj^1\backslash\{0,1,\infty\})\simeq S_3$. We frame the $\GT_0\adj$representations functorially with the category $\Ger(\GT_0)$ (defined in \textbf{sec.2.1}) whose isomorphism classes are germs of representations of $\GT_0$ for the topology generated by finite-index subgroups. 

\subsection*{Acknowledgements.}

I would like to thank Noam Elkies for the proof of \textbf{lem.3}, and Colin Fourel for the introducion to exit-path categories. Also Benjamin Enriquez, Leila Schneps and François Gatine for general discussions around the paper. No artificial intelligence was involved in the preparation of this article.

\section{\tywr Preliminaries.}

\subsection{\tywr Germs of representations.}

Let $\Gamma$ be a topological group and $R$ a ring. All representations are $R\adj$linear on free $R\adj$modules of finite rank. A representation \textbf{defined on a open subgroup} of $\Gamma$ is a pair $(U,V)$ (simply denoted $V$), where $V$ is in $\Rep_R(U)$ and $U$ an open subgroup of $\Gamma$. A morphism between two such representations $V_1$, $V_2$ is a $R\adj$linear morphism $V_1\rightarrow V_2$ such that there exists a open subgroup $U_3\subset U_1\cap U_2$ for which it is $U_3\adj$equivariant. This category is noted $\Ger_R(\Gamma)$, and one has $$ \Hom_{\Ger_R(\Gamma)}(V_1,V_2) = \colimite{U_3\subset U_1\cap U_2} \Hom_{\Rep_R(U_3)}(V_1,V_2) \ \subset \Hom_{R}(V_1,V_2)$$ A \textbf{germ} is an isomorphism class in $\Ger_R(\Gamma)$. When $k$ is a field this is how  we define sums and tensor products. Let $V_1,V_2$ be representations of $\Gamma$ defined on $U_1,U_2$. The product $V_1\otimes V_2$ and the sum $V_1\oplus V_2$ are the representations defined on $U_1\cap U_2$. The internal Hom is the representation $ \underline{\Hom}(V_1,V_2)$, whose vectors are $k\adj$linear morphisms $V_1\rightarrow V_2$, defined on $U_1\cap U_2$. Finally if $V$ is a representation defined on $U$ then $V^{*}:= \underline{\Hom}(V,k)$ is defined on $U$. $\Rep_k(\Gamma)$ has a structure of a $k\adj$linear tannakian category. Assume that $\Gamma$ is a profinite group, then $\Ger_k(\Gamma)$ is the category of representations defined over a finite-index subgroup of $\Gamma$. In other words $\Ger_k(\Gamma)$ is the tannakian category obtained by trivializing objects with finite image, that is to say $\Ger_k(\Gamma)$ is equivalent to the quotient category (in the sense of \cite{milne2007}) of $\Rep_k(\Gamma)$ by the subcategory of representations with finite image. Regarding tannakian groups, $\Gamma$ is the biggest profinite quotient of $\Gamma^{\text{pro-alg,} k}$ and therefore the tannakian group of $\Ger_k(\Gamma)$ is the connected component of the identity in $\Gamma^{\text{pro-alg}, k}$.

\subsection{\tywr Equivariant functors and associated germs.}

We follow \cite{shinder} for the following definitions. Let $\cat{C}, \cat{A}$ be categories. $\cat{Fun}(\cat{C},\cat{A})$ denotes the category of functors $\cat{C}\longrightarrow \cat{A}$. 

\begin{defi}\tywr  A \textbf{strict action} of a group $\Gamma$ on $\cat{C}$ is given by a family $((-)^{\gamma})_{\gamma\in \Gamma}$ of equivalences of categories such that $$ (-)^{\gamma\sigma} = ((-)^{\gamma})^{\sigma} $$ Such an action induces one on the category $\cat{Fun}(\cat{C},\cat{A})$ by setting $$F^{\gamma}(-):=  F((-)^{\gamma}) $$
\end{defi}

\begin{defi}\tywr  A functor $F$ in $\cat{Fun}(\cat{C},\cat{A})$ is said to be $\Gamma\adj$equivariant when there exists a family of natural transformations $(F\Rightarrow F^{\gamma})_{\gamma\in\Gamma}$ such that for all $\gamma,\sigma\in\Gamma$ we have the following commutative diagram $$ \xymatrix{F \ar@{=>}[rd]\ar@{=>}[r] & \ar@{=>}[d] F^{\sigma} \\ & F^{\gamma\sigma}}   $$ where the vertical arrow is $(F \Rightarrow F^{\gamma})^{\sigma}$.
\end{defi}

\begin{prop}\tywr Assume that the orbits of $\Gamma$ on objects and morphisms of $\cat{C}$ are finite. Then any $\Gamma\adj$equivariant functor in $R\adj$modules induces a functor with values in $\Ger_R(\Gamma)$. If there is a projective system of rings $(R_i)_i$ whose limit is $R$ and a compatible projective system of $\Gamma\adj$equivariant functors $F_i$ in $R_i\adj$modules then $X\mapsto \limite{i} F_i(X)$ induces a functor with values in $\Ger_R(\Gamma)$.
\preu{Let $F$ be a $\Gamma\adj$equivariant functor. If $X$ is an object in $\cat{C}$ let $H_X = \{\gamma\in \Gamma, X^{\gamma} = X\}$. Then the equivariance induces a group morphism $H_X\lfl \Aut_{R\adj\cat{Mod}}(F(X))$. Hence $(H_X,F(X))$ is an object in $\Ger_R(\Gamma)$. To verify that it is functor comes from the fact that the $\Gamma\adj$equivariance is given by natural transformations, so that for any morphism $\varphi : X\fl Y$ we get a morphism $F(\varphi) : F(X)\fl F(Y)$ defined on $H_{\varphi}:=\{\gamma\in H_X\cap H_Y, \varphi^{\gamma} = \varphi\}$. The functor $X\mapsto \limite{i} F_i(X)$ is a functor in $R\adj$modules and the subgroup $H_X$ acts on each $F_i(X)$ therefore on the limit.}
\end{prop}

\section{\tywr Linear dessins.}

\subsection{\tywr Dessins d'enfants.}

Here we recall briefly Grothendieck's theory of dessins d'enfants; for other references see \cite{dessindenfants}, \cite{leila}. Let $S$ be a compact Riemann surface. The fundamental theorem which started the theory is the following

\begin{thm}{\tywr (Belyi, \cite{belyi}) }\tywr $S$ admits a Belyi function if and only if it is biholomorphic to $X(\C)$ where $X$ is a smooth projective curve over $\Qb$.
\end{thm}

Now the key point is to see that there is a unique structure of Riemann surface on the sphere minus three points so that if $S$ admits a Belyi function $\beta$ then the Riemann surface structure on $S\backslash\beta^{-1}(\{0,1,\infty\})$ is completely determined by the topological cover $S\backslash\beta^{-1}(\{0,1,\infty\})\lfl \Proj^1(\C)\backslash\{0,1,\infty\}$. Finally thanks to Riemann's existence theorem, $S$ is unique as the compactification of $S\backslash\beta^{-1}(\{0,1,\infty\})$. Now the topological cover is determined by the action of $\pi_1(\Proj^1(\mathbb C)\backslash\{0,1,\infty\},\star)$ on $\beta^{-1}(\star)$, the group being identified with $F_2=\langle x,y,z  | xyz=1\rangle$ the free group on two generators in such a way that $x$ (resp. $y$, $z$) is a loop around $0$ (resp. $1$, $\infty$). Each such cover can also be represented by a \textbf{dessin d'enfant} in the following way: consider $\Gamma:=\beta^{-1}([0,1])$ as a bipartite graph embedded in $S$ whose black (resp. white) vertices are the elements of $\beta^{-1}(0)$ (resp. $\beta^{-1}(1)$). Conversely each such dessin d'enfant induces a finite action of $F_2$: $x$ (resp. $y$) is the cyclic permutation of edges around black (resp. white) vertices, following the orientation of $S$. For example:
$$ x \mapsto (1\ 2\ 3\ 4)(7\ 8) \qquad y \mapsto (3\ 5\ 6)(1\ 7\ 8) $$
\begin{center}
\includegraphics{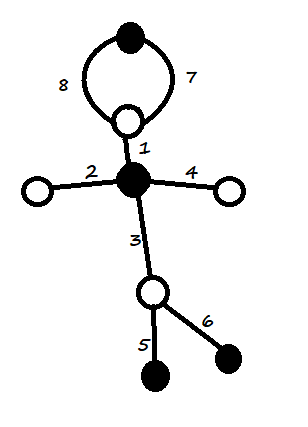} 
\end{center}

In what follows we use the term \textbf{dessin} for a finite action of $F_2$, and so as to not be confused $\mathcal D$ will generically refer to the dessin and $A$ to the set on which $F_2$ acts. We denote by $A_{\xi}$ the set of orbits of $A$ under the action of $\xi\in\{x,y,z\}$. When the dessin d'enfant is drawn, $A$ labels its edges, $A_x$ labels its black vertices, $A_y$ labels its white vertices and $A_z$ labels its faces so that the projection map $A\fl A_x\times A_y$ sends an edge to the pair made of the black vertice and the white vertice at its ends, and finally $A\fl A_z$ sends an edge to the upper-adjacent face so that for the above example $8\mapsto \mathrm{internal \ face}, \ n\neq 8\mapsto \mathrm{external \ face}$\footnote{\textit{internal} and \textit{external} have the meaning of \textit{bounded} and \textit{unbounded} in this drawing because it is on the plane but on the sphere this would make no sense.}.

\begin{defi}\tywr A dessin $\mathcal D$ is said to be \textbf{connected} if the action of $F_2$ is transitive. Its \textbf{monodromy group}, denoted $G(\mathcal D)$, is the image of $F_2$ in the permutation group of $A$. Its \textbf{degree}, denoted $\deg \mathcal D$, is the size of $A$. A dessin $\mathcal D$ is said to be \textbf{regular} if the action of $G(\mathcal D)$ is transitive and free, or equivalently if $\mathcal D$ is connected and $\deg \mathcal D = |G(\mathcal D)|$.
\end{defi}

\begin{prop}\tywr There is a commutative diagram of equivalences $$\xymatrix{ \{\text{Belyi functions}\} \ar[d] & & \ar[d]\ar[ll] \mathrm{Et}(\Proj^1_{\Qb}\backslash\{0,1,\infty\}) \\ \{\text{dessins d'enfants}\}  \ar[r] &  F_2\adj\cat{FinSets} & \ar[l]\widehat{F_2}\adj\cat{FinSets}} $$
\end{prop}

The reciprocical implication of Belyi's theorem boils down to saying that the forgetful functor $(X\fl \Proj^1)\mapsto X$ is essentially surjective from the category of Belyi functions to the category of smooth projective curves defined over $\Qb$. As pointed out by \cite{petrov} Belyi's proof implies that any finite subset of $X(\Qb)$ sits inside the ramification locus of at least one Belyi function. In fact one can say a little bit more

\begin{prop} \tywr The forgetful functor is essentially surjective on maps, i.e. any map $Y\fl X$ comes from a map between dessins $\mathcal D'\fl\mathcal D$.
\preu{Choose a Belyi function 
$\beta$ on $X$ such that its ramification set contains the ramification values of $Y\fl X$, then $\beta$ induces by pre-composition a morphism $Y\fl\Proj^1$ étale over $\Proj^1\backslash\{0,1,\infty\}$. Hence the result taking $\mathcal D'$ the dessin for $Y\fl\Proj^1$ and $\mathcal D$ for $X\fl\Proj^1$.}
\end{prop}


The genus $g(\mathcal D)$ of a connected dessin is the one of any surface on which it is drawn, or by the Euler formula for graphs $$ 2-2g(\mathcal D) =  |A_x| + |A_y|-\deg \mathcal D + |A_z| $$ We can define the product $\mathcal D\mathcal D'$ by considering the diagonal action on the product set $A\times A'$ and the disjoint union $\mathcal D\coprod\mathcal D' $ by considering the action on the disjoint union $A\coprod A'$. In the category of topological covers product of dessins corresponds to fiber product over the base $\Proj^1\backslash\{0,1,\infty\}$. From this we can define the Burnside ring of $F_2$, noted $B_{F_2}$, as the $\Z\adj$module generated by isomorphism classes of dessins with the relations $$ [\mathcal D\coprod \mathcal D'] = [\mathcal D] + [\mathcal D'] $$ and endowed with the unique ring structure compatible with the $\Z\adj$module and the relations $$ [\mathcal D][\mathcal D'] = [\mathcal D\mathcal D'] $$ Call $\mathrm{Sub}(F_2)$ the set of finite-index subgroups of $F_2$. If $\mathcal D$ is a dessin then we can look at the family made of numbers of fixed points $(|A^H|)_{H}$ in $\Z^{\mathrm{Sub}(F_2)}$. It is a theorem of Burnside that the extended map between rings is injective $$\Burn_{F_2}\hookrightarrow \Z^{\mathrm{Sub}(F_2)}$$ Let us prove here the following from which the injectivity of the morphism is a corollary.
\begin{lem} Let $\mathcal D$, $\mathcal D'$ be connected dessins. If $H'$ is the stabilizer in $F_2$ of an element $a'$ in $A'$ then there is a bijection $$ \Hom(\mathcal D',\mathcal D) \simeq A^{H'} $$ In particular if $\mathcal D, \mathcal D'$ have the same image in $\Z^{\mathrm{Sub}(F_2)}$ then $\mathcal D\simeq \mathcal D'$.
\preu{$\mathcal D'$ is isomorphic to $F_2/H'$ endowed with the left-translation action of $F_2$, by sending $a'$ to $[1]$. Now since $\mathcal D'$ is connected, a map $\varphi : \mathcal D'\fl\mathcal D$ is determined by the image of $a'$ which has to be a fixed point by $H'$. The map $ \Hom(\mathcal D',\mathcal D)\fl A^{H'}$, $\varphi \mapsto \varphi(a')$ is therefore injective. It is surjective since we can check that the formula $\varphi(g\cdot a') = g\cdot b$, defines a morphism $\varphi : \mathcal D'\fl\mathcal D$ as long as $b\in A^{H'}$.

If $\mathcal D, \mathcal D'$ have the same image in $\Z^{\mathrm{Sub}(F_2)}$ then there is a map $\mathcal D'\fl \mathcal D$ and a map $\mathcal D\fl\mathcal D'$, hence an isomorphism.}
\end{lem}

\subsection{Definition.}

\begin{defi} A \textbf{linear dessin} is a finite-dimensional representation of $F_2$ whose monodromy is finite. The additive category they form is denoted $\cat{Lin}$.
\end{defi}

Let $V$ be a linear dessin defined over $\C$. Call $G(V)$ its monodromy group. Then as a $G(V)\adj$representation over $\C$ it is determined by the trace character $\chi : G(V)\lfl \C$. In the case where $V$ is the permutation representation induced by a dessin notice that $$\chi(g) = |A^g|$$ so that $\chi$ can only access number of fixed points under cyclic subgroups.

\begin{exem} The first example where two finite actions are not isomorphic but their linearizations over $\Q$ are, is $\GL_3(\F_2)$ acting on lines or on planes in $\F_2^3$. Indeed a non-degenerate bilinear form realizes a bijection between the two sets so that we can check they have the same number of fixed points. However this bijection is not $\GL_3(\F_2)\adj$invariant, otherwise we could find a line $L$ and a plane $P$ having the same stabilizers, which is absurd whether $L\subset P$ or $L\cap P = \{0\}$. Now $\GL_3(\F_2)\simeq \PSL_2(\F_7)$ which inherits the usual generators of $\PSL_2(\Z)$ through the map $$ F_2\lfl \PSL_2(\F_7) \qquad x \mapsto \begin{pmatrix}1 & 1\\ -1 & 0\end{pmatrix} \quad y\mapsto \begin{pmatrix}0 & 1\\ -1 & 0\end{pmatrix} $$ For more on this example see \textbf{ex.5} and the connection with the Klein quartic. The two aforementioned dessins d'enfants are 

\begin{center}\includegraphics[scale=0.6]{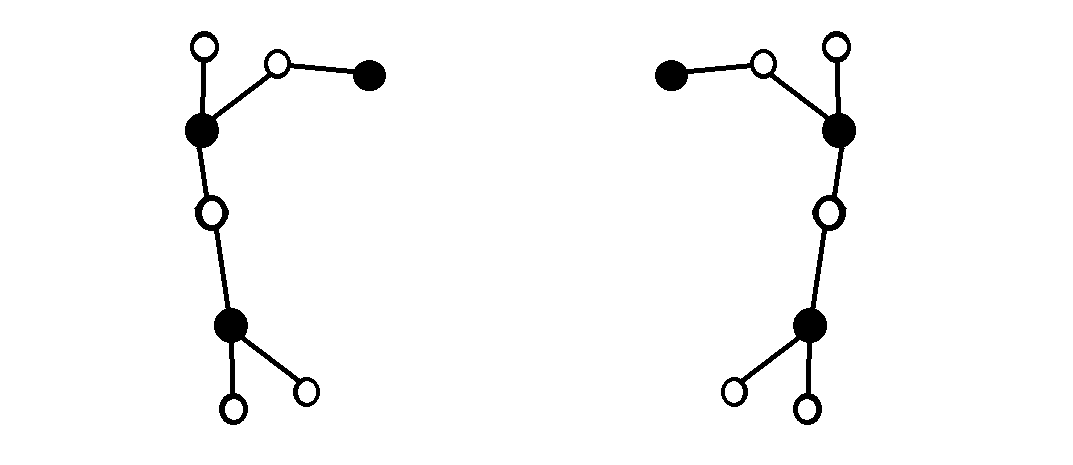}\end{center}

\end{exem}

Overall we can define a functor $\mathscr V$ sending a dessin to its linearization seen as a $\Z[F_2]\adj$module with the property that $$ \mathscr V(\mathcal D_1 \coprod \mathcal D_2) \simeq \mathscr V(\mathcal D_1) \oplus \mathscr V(\mathcal D_2) $$ $$ \mathscr V(\mathcal D_1\mathcal D_2)\simeq \mathscr V(\mathcal D_1)\otimes \mathscr V(\mathcal D_2) $$ so that we have an induced map $\Burn_{F_2}\lfl \Repring_{F_2}$ to the Grothendieck ring of the tensor category generated by finite-monodromy representations of $F_2$.

\textbf{Ex. 1} shows that the map $\Burn_{F_2}\lfl \Repring_{F_2}$ is not injective. Elements in the kernel are called Brauer relations (for $F_2$). They have been determined for finite groups \cite{brauerrel} which in our case somewhat gives half of what we are interested in, because for a given representation $V$ we want to keep both the data of the $G(V)\adj$representation and of the map $F_2\fl G(V)$. Still we can define what we call a \textbf{free locus} made of determinantal hypersurfaces $\mathscr Z(V)$ in order to handle the isomorphism class of $V$. We speak of a \textit{quantization phenomenon} \cite{igor} since the free locus is made of a hypersurface $\mathscr Z_n(V)$ for each integer $n$, and $\mathscr Z(V)=\mathscr Z(V')$ means $\mathscr Z_n(V)=\mathscr Z_n(V')$ for all $n$. The definition of $\mathscr Z_n(V)$ generalizes $\mathscr Z_1(V)$ which is given by the homogeneous equation in three variables $T_0,T_1,T_2$ $$ \det_{V}(T_0\mathrm{Id}+T_1x+T_2y) = 0 $$ where in the determinant $x,y$ are identified with their induced automorphisms of $V$. They verify the following property $$ \mathscr Z(V_1\oplus V_2) = \mathscr Z(V_1)\cup \mathscr Z(V_2) $$ There are counter-examples given in \cite{igor} where $V$ is irreducible but $\mathscr Z_1(V)$ is a reducible hypersurface. However \cite[Thm 3.1]{igor} states that if $V$ is irreducible then there exists a $n_0$ such that for all $n\geqslant n_0$, $\mathscr Z_n(V)$ is an irreducible hypersurface. Observe that if for each $g\in F_2$ we replace $F_2$ by $\Z\hookrightarrow F_2$ ($1\mapsto g$) then the whole free loci is determined by the component $n=1$ which is just the characteristic polynomial evaluated at $g$ ; the data for all $g$ altogether recovers the $G(V)\adj$representation. Still we can say more

\begin{prop} Let $V,V'$ be two linear dessins.

\begin{itemize}
\item If $\mathscr Z(V)=\mathscr Z(V')$ then there exists an isomorphism $G(V)\overset{\sim}{\lfl} G(V')$ making the following diagram commute $$ \xymatrix{ F_2 \ar[d] \ar[rd]& \\ G(V) \ar[r]^{\sim} & G(V')  } $$

\item Assume $V,V'$ are irreducible. Then $\mathscr Z(V)=\mathscr Z(V')$ if and only if $V\simeq V'$.
\end{itemize}
\preu{This is a straightforward application of \cite[Thm 3.1]{igor} for representations of finite groups together with a set of two generators.}
\end{prop}


\subsection{\tywr The Galois action.}

From the short exact sequence of étale fundamental groups $$ 1\fl \underset{\simeq \widehat{F_2}}{\pi_{1,\mathrm{ét}}(\Proj^1_{\Qb}\backslash\{0,1,\infty\})}\lfl \pi_{1,\mathrm{ét}}(\Proj^1_{\Q}\backslash\{0,1,\infty\}) \lfl \GQ\fl 1 $$ we deduce a morphism $$ \GQ \lfl \Out(\widehat{F_2}) $$ This morphism can be lifted to $\Aut(\widehat{F_2})$ \cite{tangbpoints}, and Belyi's theorem implies that it is injective. We can therefore induce a strict action of $\GQ$ on $F_2\adj\cat{FinSets}$ leading to a mysterious faithful action $$ \GQ \agit \{\text{dessins}\}_{/\text{iso}} $$ Very little is known in general except that complex conjugation swaps mirror-equivalent dessins like in example 2. One way of determining an orbit is to make a list of Galois invariants, among them we find

\begin{prop} (\cite[Thm. 4.11]{dessindenfants}) \tywr Degree, monodromy group, regularity, connectedness, cycle decompositions of $x,y,z$ and the genus are Galois invariants.
\end{prop}

\begin{defi}\tywr A dessin is said to be \textbf{rational} if it is alone in its Galois orbit.
\end{defi}

If a Belyi function $X\fl\Proj^1$ defined over $\Q$ then its dessin is rational, but it is not true that a rational dessin sits on a cover defined over $\Q$ (\cite{debes},\cite{molyakov}). The action of $\Aut(\widehat{F_2})$ commutes with products and sums, so that we can reformulate the action of $\GQ$ via a group morphism $$ \GQ \lfl \Aut(\Burn_{F_2}) $$ Rational dessins therefore generate a sub-ring of $\Burn_{F_2}$ invariant by $\GQ$. The product of Galois conjugates of dessin is rational, but in general not connected.

\begin{prop}\tywr If a connected component $\mathcal D_i$ in the decomposition of a rational dessin $\mathcal D$ has a Galois invariant different from all other components then $\mathcal D_i$ is rational.
\preu{Indeed, decompose a rational dessin $\mathcal D$ into its connected component $\mathcal D_1,\ldots,\mathcal D_n$. For all $\gamma\in\GQ$, $\mathcal D\simeq \mathcal D^{\gamma}$ and therefore there is a permutation $\sigma$ of $\{1,\ldots,n\}$ such that $\mathcal D_i^{\gamma}\simeq \mathcal D_{\sigma(i)}$, so that in particular $\mathcal D_{\sigma(i)}$ and $\mathcal D_{i}$ have the same Galois invariants. Which in the case where $\mathcal D_j$ is the only to have some Galois invariant, implies that $\mathcal D_j$ is rational.}
\end{prop}

Therefore we can easily deduce the rationality of dessins by considering products of conjugates of known orbits of dessins and their elementary Galois invariants. Applying this we are able to determine the rationality of some dessins without much effort.

\subsubsection{\tywr Moduli fields.}

Let $\GQ$ acts on a set $S$ with finite orbits. \textbf{The moduli field} of $s\in S$, denoted $\mathscr M(s)$, is the number field defined by the relation $$ \Gal(\Qb|\mathscr M(s)) = \Stab_{\GQ}(s) $$ The moduli field of a dessin (resp. linear dessin) is by definition the one given by the corresponding $\GQ\adj$actions on isomorphism classes of dessins (resp. linear dessins), i.e. $$ \Gal(\Qb|\mathscr M(\mathcal D)) = \{\gamma\in\GQ, \mathcal D \simeq \mathcal D^{\gamma}\} $$ $$ \Gal(\Qb|\mathscr M(V)) = \{\gamma\in\GQ, V \simeq V^{\gamma}\} $$ A dessin $\mathcal D$ is then rational if and only if $\mathscr M(\mathcal D) = \Q$. Since an isomorphism between two actions induce an isomorphism between the permutations representations we always have $\mathscr M(\mathscr V(\mathcal D))\subset \mathscr M(\mathcal D)$.

\begin{prop}\tywr Let $\mathcal D$ be a connected dessin with cyclic stabilizers in $G(\mathcal D)$. Then $$\mathscr M(\mathscr V(\mathcal D)) = \mathscr M(\mathcal D)$$
\preu{Call $V:=\mathscr V(\mathcal D)$. By the above remark we only have to prove $\mathscr M(\mathcal D)\subset \mathscr M(V)$. Let $\gamma\in \GQ$ and call $H$ the stabilizer in $F_2$ of $a\in A$ for the dessin $\mathcal D$. Let $g\in H$ an element generating the image of $H\subset F_2\fl G(\mathcal D)$. According to \textbf{lem.1} $$|\Hom(\mathcal D,\mathcal D^{\gamma})| = |A^g| = \Tr_{V^{\gamma}}(g) $$ where the fixed points are taken for the dessin $\mathcal D^{\gamma}$. But if $V\simeq V^{\gamma}$ then $\Tr_V(g) = \Tr_{V^{\gamma}}(g)$, and we also have that $$\Tr_{V}(g) = |\Hom(\mathcal D,\mathcal D)|\geqslant 1$$ Therefore if $V\simeq V^{\gamma}$ then there is a map $\mathcal D\fl\mathcal D^{\gamma}$ which is an isomorphism because $\deg \mathcal D = \deg \mathcal D^{\gamma}$.}
\end{prop}

Let $V$ be an irreducible linear dessin, let us come back to the free loci perspective. We saw in \textbf{prop.3} that for all $\gamma\in \GQ$, $\mathscr Z(V) = \mathscr Z(V^{\gamma})$ is equivalent to $V\simeq V^{\gamma}$, in other words $\mathscr M(V)$ is the fixed field of $\{\gamma\in \GQ, \mathscr Z(V) = \mathscr Z(V^{\gamma})\}$ and therefore $\mathscr M(V)$ is the field generated by the $M_n(V)$ where $\mathscr M_n(V)$ is the fixed field of $\{\gamma\in\GQ, \mathscr Z_n(V) = \mathscr Z_n(V^{\gamma})\}$.

\section{Cohomology of a linear dessin.}

The category $\cat{Loc}(\Proj^1\backslash\{0,1,\infty\})$ of locally constant sheaves on $\Proj^1\backslash\{0,1,\infty\}$ is equivalent to $\Rep(F_2)$. So that looking at a linear dessin $V$ is the same as looking at its associated sheaf $\mathcal F$. If $\beta$ is a Belyi function on $S$ and $\mathscr V(\mathcal D)$ the associated linear dessin over $\Z$ then $\mathcal F$ is the restriction to $\Proj^1\backslash\{0,1,\infty\}$ of $\beta_*\underline{\Z}$, where $\underline{\Z}$ is the constant sheaf on $S$. Now consider the stratification $\mathscr S$ of $\Proj^1$ for $\{0,1,\infty\}$ and $\Proj^1\backslash\{0,1,\infty\}$. Then $\beta_*\underline{\Z}$ is a constructible sheaf for $\mathscr S$, which can be thought as the canonical extension of $\mathcal F$ to $\Proj^1$ through $\iota : \Proj^1\backslash\{0,1,\infty\}\hookrightarrow \Proj^1$ which is right-adjoint to the restriction functor $\cat{Const}(\mathscr S) \lfl \cat{Loc}(\Proj^1\backslash\{0,1,\infty\})$ from the category of constructible sheaves for the stratification $\mathscr S$. The exodromy equivalence \cite[Thm 5.7]{construct} states that $\cat{Const}(\mathscr S)$ is equivalent to the category of representations of $\cat{Exit}(\mathscr S)$, the so-called exit-path category of $\mathscr S$.

\begin{prop} A constructible sheaf for $\mathscr S$ is the data of a $F_2$ representation $V$ and three modules $V_P$, $P\in\{0,1,\infty\}$, endowed with maps $V_P\fl V^{\xi}$ where $\xi\in\{x,y,z\}$ is the loop corresponding to $P\in\{0,1,\infty\}$.
\preu{Let $\mathcal F$ be a constructible sheaf for $\mathscr S$. From above we choose $V$ to be the stalk $\mathcal F_{\star}$ carrying a $F_2\adj$representation, and $V_P$ the stalk of $\mathcal F$ at $P$. Now let $\xi\in\{x,y,z\}$ and $P\in\{0,1,\infty\}$ the corresponding point. We have to show that there are natural maps $V_P\lfl V$ whose image are $\xi\adj$invariant. Let $s$ be a section of $\mathcal F$ defined in a neighbourhood $U\subset \Proj^1\backslash\{0,1,\infty\}$ of $P$. Then $s$ can be restricted to $U\backslash\{P\}$ and uniquely extended to a neighbourhood $U'\backslash\{P\}$ of  $\star$. \begin{center}\includegraphics[scale=0.5]{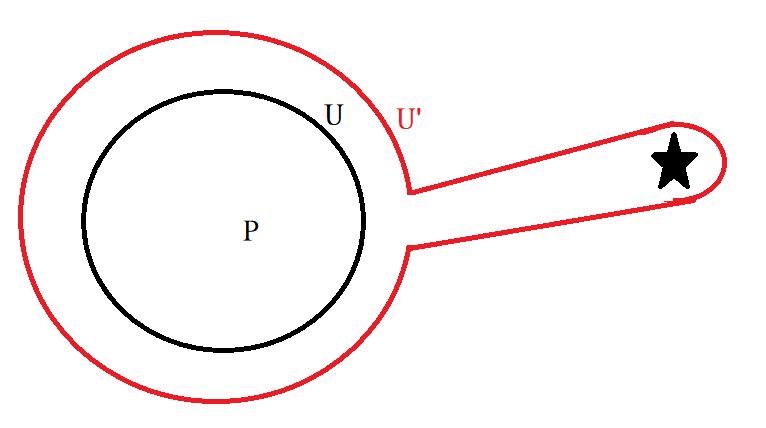}\end{center}The image of $s$ by the following composition of maps does only depend on its associated germ in $V_P=\mathcal F_P$ $$\mathcal F(U)\fl \mathcal F(U\backslash\{P\}) \overset{\sim}{\lfl} \mathcal F(U'\backslash\{P\}) \fl \mathcal F_{\star} = V$$ Since the loop $\xi$ is contractible in $U'\backslash\{P\}$, the image of $s$ in $V$ has to be $\xi\adj$invariant.} 
\end{prop}

In \cite{mikala} the exit-path category of the classical stratification of $\overline{\mathcal M_{g,n}}$ is computed. Here we have treated the case of the stratification of $\overline{\mathcal M_{0,4}}$ corresponding to $\mathscr S$ on $\Proj^1$, i.e. we have indirectly computed $\cat{Exit}(\mathscr S)$ : it is equivalent to the category having four objects $\star, 0,1,\infty$, and whose morphisms are given by $\Aut(\star)=F_2$, for all $P\in\{0,1,\infty\}$, $\Aut(P)=1$ and $$\Hom(P,\star) = F_2/\langle \xi\rangle $$ where the actions of $F_2$ by post-composition and left-translation are identified. Note that the image of a $F_2\adj$representation $V$ by the functor $\iota_* : \cat{Loc}\lfl \cat{Const}$ has the three maps $V_P \fl V^{\xi}$ equal to the identity $V^{\xi}\fl V^{\xi}$.

In \cite{shabat} the category of dessins d'enfants is extended by introducting generalized dessins d'enfants which are multiple dessins d'enfants glued on vertices of same color or centers of faces. They correspond to functions with at most three critical values on curves potentially reducible or nodal. Already in \cite{zvonk} potentially non-connected dessins are constructed as degeneracy points of families of isomorphism classes of \textbf{Fried pairs} (covers of the sphere minus four points). In \cite{shabat} it is shown that generalized dessins d'enfants appear naturally when the degeneracy is performed at the preimages of $0,1$ and $\infty$ for actual families of Fried pairs. Here such generalized dessins d'enfants also appear naturally when looking for examples of constructible sheaves which are not in the image of the functor $\cat{Loc}\fl\cat{Const}$. Indeed let $\mathcal D$ be a generalized dessin, assume for simplicity that it is the result of patching two centers of faces, one in $\mathcal Z$ and one in $\mathcal Z'$.

\begin{center} \includegraphics[scale=1]{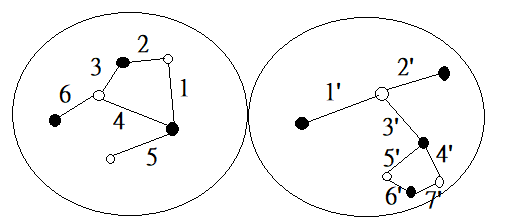} \end{center}

Let $\mathcal G, \mathcal G'$ denote their associated sheaves. After identifying $\mathcal G, \mathcal G'$ with a $F_2\adj$representation with basis given by the edges, the center of faces are given by $v,v'$ in $\mathcal G_{\infty}$, $\mathcal G'_{\infty}$,  $$ v = [1]+[3]+[6]+[5] \qquad v' = [1']+[5']+[7']+[3']+[2'] $$ The sheaf $\mathcal F$ for $\mathcal D$ is equal to $\mathcal G\oplus \mathcal G'$ on $\Proj^1\backslash\{\infty\}$ and $$ \mathcal F_{\infty} = \mathcal G_{\infty}\oplus \mathcal G'_{\infty} \mod (v,0)=(0,v') $$ Something similar can be said for patchings on white vertices or center of faces.

We can directly use $\cat{Exit}(\mathscr S)$ to define the category of generalized dessins. Indee, since $A_x$ labels the black vertices an additional set $A_0$ and a map $A_x\fl A_0$ can be use to encode the patching of black vertices, i.e. two black vertices are identified if and only if their image in $A_0$ are the same. We can write something directly analogous for white vertices and center of faces. Now the category of presheaves of finite sets on $\cat{Exit}(\mathscr S)$ is exactly the data of a $F_2\adj$set $A$ and three sets $A_P$ ($P\in\{0,1,\infty\}$) together with maps $A_{\xi}\fl A_P$ for the loop $\xi$ corresponding to $P$. Notice that in the example above there is a natural map $\mathcal{G} \oplus \mathcal G' \fl \mathcal{F}$ induced by a map between generalized dessins $\mathcal Z \coprod \mathcal Z' \lfl \mathcal D$.

The product of sets induces a \textbf{singular} product between generalized dessins. Let us denote by $\mathcal D \boxtimes \mathcal D'$ the generalized dessin whose image in the category of dessins is $\mathcal D\mathcal D'$ and three arrows being the projection maps $$(A\times A')_{\xi} \lfl A_{\xi}\times A'_{\xi}$$ For linear dessins products are replaced by tensor products and the three arrows become 
$$ V^{\xi}\otimes V'^{\xi} \lfl (V\otimes V')^{\xi} $$

\subsection{\tywr $p\adj$adic realization functors.}

Let $\mathcal O$ be the integral closure of $\Z$ in a number field $K$ and $\mathcal O_N:=\Z[\zeta_N]$ the ring of integers in $\Q(\zeta_N)$. Call $\cat{Lin}_{\mathcal O}$ the full subcategory of $\cat{Lin}$ made of representations defined over $\mathcal O$. If a linear dessin is defined over $\mathcal O[S^{-1}]$ where $S$ is a finite set of places then we can adapt what follows by avoiding the primes $p$ above which $S$ lies.

Let $\mathfrak a$ be an ideal of $\mathcal O$. Then any $V\in \cat{Lin}_{\mathcal O}$ has duals $$ V^* := \Hom_{\mathcal O}(V,\mathcal O)$$ $$V^{*\mathfrak a} := \Hom_{\mathcal O}(V ,\mathcal O/\mathfrak a)) \simeq  V^* \otimes (\mathcal O/\mathfrak a) $$ Let $\mathfrak p$ be a prime ideal in $\mathcal O$, $K_{\mathfrak p}$ denotes the completion of $K$ for the $\mathfrak{p}\adj$valuation. The comparison theorem \cite{artin} between singular and étale cohomology stands for torsion constructible sheaves. In what follows we use the property of good groups satisfied by free groups which is used in the proof of the aforementioned theorem, i.e. that if $M$ is a finite $F_2\adj$module then it is naturally a $\widehat{F_2}\adj$module and the following restricition morphism is an isomorphism  $$ \Coh^*\left(\widehat{F_2},M\right)\overset{\sim}{\lfl}\Coh^*(F_2,M) $$ Apply \textbf{prop.1} for the system of equivariants (contravariant) functors for $n\geqslant 1$ $$V\mapsto \Coh^1\left(\widehat{F_2},V^{*\mathfrak p^n}\right) $$ which after tensoring by $K_{\mathfrak p}$ gives the functor $$V\mapsto \Coh^1(F_2,V^* ; K_{\mathfrak p}) := \limite{n\geqslant 1} \Coh^1(F_2,V^{*\mathfrak p^n})\otimes K_{\mathfrak p} $$ Let $\beta : X \fl \Proj^1_{L}$ be a Belyi function on $X/L$, $W\subset X$ open, $\mathcal F = \beta_*\underline{\Z}$ and $p$ a prime number. For all $n$ there is a duality \cite[Prop. 2.2]{milne} denoted $(-)^{\vee}$ on torsion étale sheaves in $(\Z/p^n\Z)\adj$modules satisfying Poincaré duality $$ \Coh^1_{\mathrm{et}}(W,(\mathcal F/p^n \mathcal F)^{\vee}) \times \Coh^1_{\mathrm{et,c}}(W,\mathcal F/p^n \mathcal F) \lfl \Coh^2_{\mathrm{et,c}}(W,\mu_{p^n})\simeq \Z/p^n\Z $$  where $\mu_N$ denotes the group of $n\adj$th roots of unity in $\Qb$. This duality is compatible with the Galois representation defined on the finite-index subgroup $\Gal(\Qb|L)\subset\GQ$, and the action on $\Z/p^n\Z$ is given by the cyclotomic character $\GQ\lfl (\Z/p^n\Z)^{\times}$. The limit taken over $n$ gives the $p\adj$adic cyclotomic character denoted $\Q_p(1)$. This duality between Galois representations can extend to a subgroup of $\Aut(\widehat{F_2})$ admitting a cyclotomic character. We will see in the next section that the Grothendieck-Teichmüller group is well-suited for that.

\subsubsection{\tywr Cohomology on $\Proj^1$.}

As mentioned above given a linear dessin $V$, we can associate to it a constructible sheaf on $\Proj^1$ for the stratification $\mathscr S$. Let us then compute the cohomology of its dual on $\Proj^1$. Define $\Coh^1(\Proj^1,V^*)$ to be the kernel of \begin{eqnarray*} \Coh^1(F_2,V^*) & \overset{\phi_{V}}{\lfl} & \bigoplus_{\xi\in\{x,y,z\}} (V^{\xi})^* \\ v & \longmapsto & \oplus v(\xi)_{|V^{\xi}} \end{eqnarray*}

Recall the definition of $\GT_0$. Let $\theta,\omega$ be the automorphisms of $\widehat{F_2}$ defined by $$\theta(x)=y, \ \theta(y)=x \qquad \omega(x)=y, \ \omega(y)=z$$ In the following we identify the image of $\langle \theta,\omega\rangle$ in $\Out(\widehat{F_2})$ with the permutation group $S_3$ acting on the three conjugacy classes $|x|,|y|,|z|$.

Recall that if $g$ is an element in a profinite group $H$ then the map $\Z\fl H, \ n\mapsto g^n$ extends to a map $\widehat{\Z}\fl H$ satisfying the exponential rule $(g^{\nu})^{\eta} = g^{\nu\eta}$, for all $\nu,\eta\in \widehat{\Z}$. We follow the equivalent definition of $\GT_0$ as described in \cite{schnlochinvent}.

\begin{defi} $\GT_0$ is the set of elements $\gamma\in \Aut(\widehat{F_2})$ such that
\begin{itemize}
\item $\gamma(x) = x^{\lambda}$ where $\lambda\in\widehat{\Z}^{\times}$.
\item $\gamma$ commutes in $\Out(\widehat{F_2})$ with $S_3$.
\end{itemize}
\end{defi}

These properties imply that $\GT_0$ is a subgroup of $\Aut(\widehat{F_2})$ and that $\lambda : \GT_0\lfl \widehat{\Z}^{\times}$ is a group homomorphism. The image of the injection $\GQ\hookrightarrow \Aut(\widehat{F_2})$ lies in $\GT_0$ because:
\begin{itemize}
\item the so-called branch cycle argument \cite{tangbpoints} implies that since we chose a rational tangential basepoint at $0$, the action of $\GQ$ on the pro-loop $x\in F_2\hookrightarrow \widehat{F_2}$ has to be in the profinite group generated by $x$.
\item the group $S_3$ identifies with the group of automorphisms of $\Proj^1_{\Qb}\backslash\{0,1,\infty\}$ which are all defined over $\Q$.
\end{itemize}

\begin{prop} $\lambda:\GT_0\lfl \widehat{\Z}^{\times}$ extends the cyclotomic character.
\preu{Consider the family of dessins $\mathcal D_n$ defined by $x\mapsto (1 \ 2 \ \ldots \ n), \ y \mapsto 1$, whose Belyi functions on $\Proj^1$ can be chosen to be $t\mapsto t^n$. In that case $\Aut(\mathcal D_n)$ is identified with $\mu_n$. On one hand $\GQ$ acts on $\Aut(\mathcal D_n)$ via the cyclotomic character modulo $n$, and on the other hand $\GT_0$ acts on $\Aut(\mathcal D_n) \simeq F_2/\langle x^n=y=[x,y]=1 \rangle$ via multiplication by $$\xymatrix{\GT_0 \ar[rr]^{\lambda \mod n} & & (\Z/n\Z)^{\times}}$$ Taking the limit over $n$ yields the result.}
\end{prop}

If $p$ is a prime number then $\widehat{\Z}\fl \Z_p$ induces a morphism $\lambda_p : \GT_0\lfl \Z_p^{\times}$. If $F$ is a finite extension of $\Q_p$ then set $F(n) : = F\otimes \Q_p(n)$ where $\Q_p(n)$ is the character $\lambda_p^n$ ; if $M$ is an $F\adj$representation (or $\mathcal O\adj$representation) of $\GT_0$ then $$M^{\vee}:=\Hom_F(M,F(1)) \qquad  (\ \mathrm{or} \ \Hom_{\mathcal O}(M,F(1))\ )$$

\begin{prop}\tywr Let $\mathfrak p$ be a prime of $\mathcal O$. There is a contravariant functor $$\mathcal M_{\mathfrak p} : \mathrm{Lin}_{\mathcal O} \lfl \Ger_{K_{\mathfrak p}}(\GT_0) $$ such that if $\beta:X\fl \Proj_L^1$ is a Belyi function where $X$ and $\beta^{-1}(\{0,1,\infty\})$ are defined over $L$ and $V$ is the associated linear dessin then there is an isomorphism in $\Ger_{\Q_p}(\GQ)$ $$  \mathcal M_p(V) \simeq \mathrm{T}_p(\mathrm{Jac}(X)) $$
\end{prop}

\preu{The decomposition $\Proj^1 = \Proj^1\backslash\{0,1,\infty\}\cup \{0,1,\infty\}$ induces a long exact sequence in cohomology with compact support for the torsion sheaf $\mathcal F/p^n\mathcal F$ : $$  \Coh^0_{\mathrm{et,c}}(\Proj^1\backslash\{0,1,\infty\}, \mathcal F/p^n\mathcal F)\lfl \Coh^0_{\mathrm{et}}(\Proj^1, \mathcal F/p^n\mathcal F) \lfl \Coh^0_{\mathrm{et}}(\{0,1,\infty\}, \mathcal F/p^n\mathcal F) $$ $$\lfl \Coh^1_{\mathrm{et,c}}(\Proj^1\backslash\{0,1,\infty\}, \mathcal F/p^n\mathcal F)\lfl\Coh^1_{\mathrm{et}}(\Proj^1, \mathcal F/p^n\mathcal F) \lfl \Coh^1_{\mathrm{et}}(\{0,1,\infty\}, \mathcal F/p^n\mathcal F)=0 $$ As $\Proj^1\backslash\{0,1,\infty\}$ is not proper the first group is trivial. In the case where $V$ (defined over $\Z$) is the linear dessin induced by $\beta : X\fl \Proj^1_L$ we have an isomorphism $\mathcal F/p^n\mathcal F\simeq \beta_{*}\left(\underline{\Z/p^n\Z}\right)$ giving a functorial isomorphism $$ \Coh^1_{\mathrm{et}}(\Proj^1, \mathcal F/p^n\mathcal F) \overset{\sim}{\lfl} \Coh^1_{\mathrm{et}}(X, \Z/p^n\Z) $$ because $\beta$ is a finite morphism  \cite[\href{https://stacks.math.columbia.edu/tag/03QP}{Proposition 03QP}]{stacksp}. Taking the limit over $n$ and applying Poincaré duality leads to $$ 0 \fl \Coh^1_{\mathrm{et}}(X, \Q_p)^{\vee} \lfl \Coh^1(F_2,V^*;\Q_p) \lfl \bigoplus_{P\in\beta^{-1}(\{0,1,\infty\})} (\mathcal F_P\underset{\Z}{\otimes} \Q_p)(1) \lfl (\Coh^0_{\mathrm{et}}(\Proj^1,\mathcal F))^{\vee}\simeq \Q_p(1)  $$ In general by setting $$ \mathcal M_p(V) := \left(\limite{n}\Coh^1(\Proj^1,V^{*p^n})\right)\otimes K_{\mathfrak p}$$ the desired isomorphism between $\Q_p\adj$vector spaces follows from the identification $\mathcal F_P \simeq V^{\xi}$, where $\xi$ is a loop turning once around $P$.

Finally let us prove that in the category $\Ger(\GT_0)$ the representation $\mathcal M_{\mathfrak p}(V)$ is a sub-representation of $M'=\Coh^1(F_2,V^*;K_{\mathfrak p})$. To show that let us consider the finite-index subgroup $H:=\{V^{\gamma}= V\}$ over which $M'$ is defined. Then for all $\gamma\in H$, $\xi\in\{x,y,z\}$, $(V^{\gamma})^{\xi}=V^{\gamma(\xi)} = V^{\xi}$ and we only have to show that $$\phi_V(v^{\gamma})=0 \iff \phi_V(v)=0$$ Let $m$ be the lcm of orders of the three permutations in $G(\mathcal D)$ images of $x,y,z$. Observe that $\phi_V(v)=0$ if and only if $v(\xi^m)=0$ for all $\xi\in\{x,y,z\}$. Combining the two conditions of $\GT_0$, if $\gamma\in H$ then there exists $f_{\xi}\in \widehat{F_2}$ such that $\gamma(\xi) = f_{\xi}^{-1}\xi^{\lambda(\gamma)}f_{\xi}$ and therefore \begin{eqnarray*}v^\gamma(\xi^m) & = & v(f_{\xi}^{-1}) - \gamma(\xi)^m\cdot v(f_{\xi}^{-1})+f_{\xi}^{-1}\cdot v(\xi^{m\lambda(\gamma)}) \\ (\gamma\in H) & = & v(f_{\xi}^{-1}) - \underbrace{\xi^m\cdot v(f_{\xi}^{-1})}_{= v(f_{\xi}^{-1})} +f_{\xi}^{-1}\cdot v(\xi^{m\lambda(\gamma)}) \\ & = & f_{\xi}^{-1}\cdot v(\xi^{m\lambda(\gamma)}) \end{eqnarray*} The fact that we work with finite coefficients implies that for all $\xi\in\{x,y,z\}$, the linear morphism $\widehat{\Z}\fl V$, $\mu\mapsto v(\xi^{m\mu})$ is continuous, and we also have that for all $N$, $$v(\xi^{mN}) = Nv(\xi^m) = 0 $$ hence the result.}

\begin{prop} For all $\alpha\in S_3$, there is a natural isomorphism in $\cat{Fun}(\cat{Lin}_{\mathcal O},\Ger_{K_{\mathfrak p}}(\GT_0))$ $$\mathcal M_{\mathfrak p}((-)^{\alpha})\overset{\sim}{\Longrightarrow} \mathcal M_{\mathfrak p}(-) $$
\preu{This is a consequence of the commuting relation with $S_3$. Let $V$ in $\cat{Lin}_{\mathcal O}$ and $\alpha\in S_3$. The automorphism $\alpha$ induces a map between cocycles $\mathrm{Z}^1(F_2, V^{\alpha})\overset{\alpha^*}{\lfl} \mathrm{Z}^1(F_2, V)$. Because $\alpha$ acts on $\{|x|,|y|,|z|\}$, the latter induces an isomorphism $\mathcal M_{\mathfrak p}(V^{\alpha})\overset{\alpha^*}{\lfl} \mathcal M_{\mathfrak p}(V)$. Let $\gamma \in \GT_0$. Then there is an element $h\in \widehat{F_2}$ such that $$h\gamma(\alpha(g))h^{-1} = \alpha(\gamma(g))$$ As we did above for defining the action on a finite-index subgroup, assume that $V^{\gamma} = V$. The relation above implies that multiplication by $h$ gives an isomorphism $(V^{\alpha})^{\gamma} \simeq V^{\alpha}$ so that we have the following diagram $$ \xymatrix{\mathcal M_{\mathfrak p}(V^{\alpha}) \ar[r]^{\gamma^*}\ar[d]_{\alpha^*} & \ar[d]^{\alpha^*}\mathcal M_{\mathfrak p}(V^{\alpha})  \\  \mathcal M_{\mathfrak p}(V)\ar[r]_{\gamma^*} & \mathcal M_{\mathfrak p}(V) } $$ commuting up to action by inner automorphisms which are trivial on cohomology. We check finally that the isomorphisms for all $V$ are compatible with morphisms between them so that we have a natural isomorphism $\mathcal M_{\mathfrak p}((-)^{\alpha})\overset{\sim}{\Longrightarrow} \mathcal M_{\mathfrak p}(-)$.}
\end{prop}

By a result of Faltings \cite{faltings}, as a functor the $p\adj$adic Tate module is faitfhul from the category of abelian varieties over a number field $K$ up to isogeny to $\Rep_{\Q_p}(\Gal(\Qb|K))$. Over $\Qb$ it means that if $A,A'/\Qb$ are abelian varieties the following map is an isomorphism $$ \Hom_{\Qb}(A,A')\otimes \Q_p \lfl \Hom_{\Ger_{\Q_p}(\GQ)}(\mathrm{T}_p(A),\mathrm{T}_p(A'))  $$ In particular, $A,A'$ are isogenous over $\Qb$ if and only if $\mathrm{T}_p(A), \mathrm{T}_p(A')$ induce the same germ of representations of $\GQ$.

\begin{cor}\tywr The isogeny class of $\mathrm{Jac}(X)$ over $\Qb$ is determined by $V$.
\preu{Suppose that there is an isomorphism (over $\C$) between $V$ and $V'$, associated to Belyi functions $X,X'\fl \Proj_L^1$ where $X,X'/L$. The linear dessins $V,V'$ are defined over $\Z$ so an isomorphism between them is defined over $\Q$, in fact over $\Z[\frac{1}{N}]$ for an integer $N$. Therefore for $p$ not dividing $N$, $\mathrm{T}_p(\mathrm{Jac}(X))$ and $\mathrm{T}_p(\mathrm{Jac}(X'))$ are isomorphic in $\Ger_{\Q_p}(\GQ)$ by \textbf{prop.10}. Hence the result.}
\end{cor}

If a Belyi map $X\fl \Proj^1$ is replaced by $X\fl\Proj^1\fl\Proj^1$, where $u:\Proj^1\fl\Proj^1$ is an isomorphism stabilizing $\{0,1,\infty\}$ and $\alpha\in S_3$ is induced by $u$, then \textbf{prop.11} and the \textbf{cor.1} is compatible with the fact that we have in both cases the abelian variety $\mathrm{Jac}(X)$. Since in genus $1$ the Jacobian is isomorphic to the curve, this corollary implies \textbf{Thm. 1}. In particular we can start from the Brauer relations in finite groups, classified in \cite{brauerrel}, to prove that some genus $1$ dessins yield isogenous elliptic curves. On the other hand, a theorem of Serre \cite{serre} proves that the $p\adj$adic Tate module of a non-CM elliptic curve over a number field is irreducible as a Galois representation, a statement that can be easily translated for $\Qb$ and germs of representations. As in \cite{Bleher_2022} where the aim was to construct a non-abelian irreducible representation of the Grothendieck-Teichmüller group $\GT\subset\Aut(\widehat{F_2})$, we can take here $\mathcal M_p(\mathscr V(\mathcal D))$ for $\mathcal D$ a genus $1$ dessin whose underlying elliptic curve is not CM. For some genus $1$ dessins $\mathcal D$ (see \textbf{sec.5}) the decomposition of its linearization $V$ implies that for an associated elliptic curve $E/\Qb$ the $\mathrm{T}_p(E)$ also decomposes as a germ of representations of $\GT_0$. Now when considering a genus $1$ dessin we can therefore only consider the part of the linear dessin contributing to $\Coh^1$.

\begin{defi}\tywr Let us define the genus of a linear dessin $V$ defined over $\C$ to be $$ g(V) := \frac{\dim\Coh^1(\Proj^1, V^*)}{2} $$\end{defi}

We have the following Riemman-Hurwitz type formula

\begin{prop}\tywr  $$ 2g(V) = \dim(V) +2\dim(V^{F_2}) - \sum_{\xi\in\{x,y,z\}}\dim(V^{\xi}) $$ and if $\chi$ denote the character of $V$ as a $G(V)\adj$representation  and $N$ the lcm of orders of $x,y,z\in G(V)$ then $$ 2g(V) = \chi(1) + \frac{2}{|G(\mathcal D)|}\left(\sum_{g\in G(\mathcal D)} \chi(g)\right) - \sum_{\xi\in\{x,y,z\}}\frac{1}{N}\left(\sum_{k\in\Z/N\Z}\chi(\xi^k)\right) $$
\preu{The first equality stems from the long-exact sequence mentioned in the proof of \textbf{prop.11}. The second comes from the computation of the scalar product with the trivial representation giving the dimensions of the different invariant-subspaces.}
\end{prop}

\begin{rmq} Let $\mathcal D$ be a dessin on a surface $\Sigma$ and $V=\mathscr V(\mathcal D)$. We can define a pairing $$ I_a : \Coh^1(\Proj^1,V^*)\times \Coh_1(\Sigma,\Z) \lfl \Z$$ Let $a\in A$, we can identify $\Coh_1(\Sigma,\Z)$ with the abelianization of the quotient of $\Stab(a)\subset F_2$ by the normal subgroup generated by loops based in $a$ and turning around a given vertice or center of face. If $g$ maps to a homological class $c$ then $$ I_a(v,c) = \langle v(g), [a]\rangle $$
\end{rmq}

\subsection{Method for computing endomorphisms.}

Let $V=\mathscr V(\mathcal D)$ be a linearized dessin. Then for all $p$, we have a map $$\End_{\Z[F_2]}(V^*)\lfl \End_{\Ger_{\Q_p}(\GT_0)}(\mathcal M_p(V))\hookrightarrow \End_{\Ger_{\Q_p}(\GQ)}(\mathcal M_p(V))$$ which over $\Q$ reformulates into a map $$ \End_{\Q[F_2]}(V^*)\lfl  \End_{\Qb}(\mathrm{Jac}(X))\otimes \Q$$ where $X\fl\Proj^1$ is a Belyi function for $\mathcal D$. So in this part we want to make explicit the computation of the map $$ \End_{\Z[F_2]}(V) \lfl \End(\Coh^1(\Proj^1,V^*))\simeq\End(\Coh_1(X(\C),\Z)) $$ and describe it through correspondences between curves.

\subsubsection{Explicit computation.}

Let $V$ in $\cat{Lin}_{\mathcal O}$ and us describe briefly how to explicitly $\Coh^1(\Proj^1,V^*)$.  As a sub-module of a group-cohomology group, we have to compute a complement of the coboundaries in the group of cocycles which is easy to describe since $F_2$ is a free group. For this let us set a $\C\adj$representation of $F_2$  acting by isometries on a Euclidean-normed space $(M,||\cdot||)$. Since $F_2$ is free the map $v\mapsto (v(x),v(y))$ is an isomorphism $\mathrm{Z}^1(F_2,M) \overset{\sim}{\lfl} M^2 $. We can look at the following function $|\cdot|$  defined by $$ |v|^2 := ||v(x)||^2 + ||v(y)||^2  $$ which is therefore a norm on $\mathrm{Z}^1(F_2,M)$. Remark that the map $\mathrm{Z}^1(F_2,M) \fl \mathrm{Z}^1(F_2,M')$ is compatible with the norms. We define a submodule $$ \mathrm{Q}(M) := \left\{v(x) +v(y)=x^{-1}v(x)+y^{-1}v(y)\right\} \subset  \mathrm{Z}^1(F_2,M) $$

\begin{lem} The composition $\mathrm{Q}(M)\fl\mathrm{Z}^1(F_2,M)\fl\Coh^1(F_2,M)$ is an isomorphism.
\preu{We show that $\mathrm{Q}(M)$ is the orthogonal complement of $\mathrm{B}^1(F_2,M)$. Let $v\in \mathrm{Z}^1(F_2,M)$, and call $b_m$ the coboundary $g\mapsto g\cdot m - m$. Then $v\in \mathrm{B}^1(F_2,M)$ if and only if for all $m\in M$, $(v |b_m) =0$, i.e. if and only if \begin{eqnarray*} (v | b_m)  & = & (v(x)|x\cdot m - m) + (v(y)|y\cdot m - m)\\ & = & (x^{-1}v(x)-v(x)| m)  + (y^{-1}v(y)-v(y)| m) \\ & = & (x^{-1}v(x^{-1})-v(x) +y^{-1} v(y^{-1}) -  v(y) | m) = 0 \end{eqnarray*}}
\end{lem}

Note that $\mathrm{Q}(-)$ is compatible with morphisms between modules preserving scalar products. Averaging by $G(V)$ which is finite we can find on $V$ a Euclidean norm invariant by $F_2$ starting from any Euclidean norm. We then end up with a submodule $\mathrm{Q}(V) \subset \Coh^1(\Proj^1,V^*)$ which is invariant under the ring $\End_{\mathcal O[F_2]}(V^*)$.

Now in the case of interest, i.e. $V$ is the linearization of a dessin, $\mathscr V$ is a functor with values in normed modules. Indeed we can set the norm on $\mathscr V(\mathcal D)^*$ to be the Euclidean norm with respect to the basis $([a^*])_{a\in A}$ dual of $([a])_{a\in A}$ basis of $\mathscr V(\mathcal D)$. So that we have a compatible choice of submodules $\mathrm{Q}(\mathscr V(\mathcal D)^*)$ for all $\mathcal D$ .

\subsubsection{Correspondences between dessins.}

\begin{prop} Let $X\fl \Proj^1$ be a Belyi function, $U=X\backslash\beta^{-1}(\{0,1,\infty\})$ and $\mathcal D$ an associated dessin, $V=\mathscr V(\mathcal D)$. Let $\mathcal D^2$ decompose into connected dessins $\mathcal D_1 \coprod \cdots \coprod \mathcal D_n$ so that the following fiber product decomposes as  $$ U\underset{\Proj^1\backslash\{0,1,\infty\}}{\times} U  = U_1 \coprod \cdots \coprod U_n$$ with projections maps $p_1,p_2$ and $X_i$ the compactification of $U_i$. Then $\End_{\Z[F_2]}(V^*)$ is a free $\Z\adj$module of rank $n$ and has a basis $(e_1,\ldots, e_n)$ such that the map $\End_{\Z[F_2]}(V^*)\fl\End(\Coh_1(X(\C),\Z))$ sends $e_i$ to the composition of maps $$ \Coh_1(X(\C),\Z)\overset{p_2^*}{\lfl} \Coh_1(X_i(\C),\Z)\overset{{p_1}_*}{\lfl}\Coh_1(X(\C),\Z) $$ coming from the correspondence $$ \xymatrix{X_i \ar[d]_{p_1}\ar[r]^{p_2}& X\\ X &  } $$
\preu{The ring $\End_{\Z[F_2]}(V^*)$ is canonically equal to $\left((V^*)^*\otimes V^*\right)^{F_2}=\left(V\otimes V^*\right)^{F_2}$ for the induced action on the tensor product. Now $V^*$ carries the dual basis $([a^*])_{a\in A}$ so that there is an isomorphism $$ \End_{\Z[F_2]}(V^*) = \left(V\otimes V^*\right)^{F_2} \simeq \left(V\otimes V\right)^{F_2}  $$ The tensor product corresponds to product of dessins so that we have $$ \End_{\Z[F_2]}(V^*)\simeq (\mathscr V(\mathcal D^2))^{F_2} \simeq \bigoplus _{i=1}^n (\mathscr V(\mathcal D_i))^{F_2} \simeq \Z^n $$ $e_i$ is therefore the endomorphism $\displaystyle\sum_{(a,b)\in A_i} [a]\otimes [b]^*$ where $A_i$ is the underlying set of $\mathcal D_i$. 

}
\end{prop}

\subsection{\tywr Faithful action of $\GQ$.}

The faifthfulness of $\GQ$ acting on dessins has been made more precise, it is the case on several subfamilies \cite{dessindenfants} : on genus $1$ dessins, genus $0$ trees \cite[Schneps--Lenstra]{leila}, genus $g$ dessins, on regular dessins \cite[Gonzàlez-Diez--Jaikin-Zapirain]{regulardessins}. The first case is the easiest, indeed it suffices to say that a non-trivial element of $\GQ$ acts non-trivially on at least one algebraic number which can be chosen to be the $j\adj$invariant of an elliptic curve endowed with any Belyi function, i.e. a genus $1$ dessin.

\begin{prop}\tywr The following action is faithful $$\GQ \agit \{\mathrm{linear \ dessins}\}_{/\text{iso}}$$  More precisely the action is faithful on the subfamily genus $1$ linear dessins.
\end{prop}

This is a finer result because the following is a non-injective map between $\GQ\adj$sets $$ \xymatrix{ \{\text{dessins}\}_{/\text{iso}}\ar[r]&  \{\text{linear dessins}\}_{/\text{iso}} } $$

Let us recall a theorem of Deuring \cite{deuring} : when $p\fl \infty$ there are $4\sqrt{p} + O(1)$ isogeny classes of elliptic curves over $\F_p$. Now an elliptic curve $E/\F_p$ which is not supersingular nor having $j=0$ or $1728$ is isogenous over $\overline{\F}_p$ to an elliptic curve $E'/\F_p$ if and only if it is isogenous over $\F_p$ to $E'$ or to the quadratic twist of $E'$. Since the number of those exceptional curves is negligeable when $p\fl\infty$, there are at least $2\sqrt{p}+O(1)$ isogeny classes over $\overline{\F}_p$ of elliptic curves defined over $\F_p$.

\begin{lem}\tywr Let $K|\Q$ be a finite Galois extension. Then there exists an elliptic curve $E$ defined over $K$ such that $E$ is isogenous to none of its $\Gal(K|\Q)\adj$conjugates.
\preu{Let $n = [K:\Q]$ and let $p$ be a unramified prime number that splits into prime ideals $\mathfrak p_1,\ldots, \mathfrak p_n$, on which $\Gamma=\Gal(K|\Q)$ acts simply transitively.  We can choose $p$ large enough so that there are elliptic curves $E_1,...,E_n$ defined over $\F_p$ that are pairwise non-isogenous over $\overline{\F}_p$. Let $E/K$ be any curve that reduces to $E_i$ modulo $\mathfrak p_i$, in other words assume its $j\adj$invariant is $\alpha \in K$ reducing to $j(E_i) \mod \mathfrak p_i$ for each $i$. Then for all $\gamma \in \Gamma$, $$j(E)^{\gamma} = j(E) \mod \gamma(\mathfrak p_i)$$ Therefore the family $\{E^{\gamma} \mod \mathfrak p_1\}_{\gamma\in \Gamma}$ goes through distinct isogeny classes, which implies the same statement for $\{E^{\gamma}\}_{\gamma\in \Gamma}$. }
\end{lem}

\preu{(\textbf{prop.14}) Let $\gamma \in \GQ$. Then there exists a number field $K$ not fixed by $\gamma$ and up to taking its Galois closure we can assume that $K|\Q$ is Galois. Let $E$ be an elliptic curve such as in \textbf{lem.3}. Let $\mathcal D$ be a dessin for a Belyi function on $E$. Then \textbf{cor.1} says that $E\not\sim E^{\gamma}$ implies $\mathscr V(\mathcal D)\not\simeq \mathscr V(\mathcal D^{\gamma})$, hence the result.}

\section{\tywr CM elliptic curves.}

The problem of determining whether a genus 1 dessin give rise to a CM elliptic curve has been mentioned in \cite{dessindenfants} in which the authors study self-covers of dessins. Thanks to \textbf{sec.4.2} we can obtain explicit matrices for the CM-endomorphisms. We list here some genus $1$ dessins such that their associated elliptic curves are shown to be CM either using correspondences over $\Proj^1\backslash\{0,1,\infty\}$ or using the non-trivial decomposition of their Tate modules. The last example is CM but the correspondences only induce trivial endomorphisms.

\begin{exem} \

\begin{center}\includegraphics[scale=0.25]{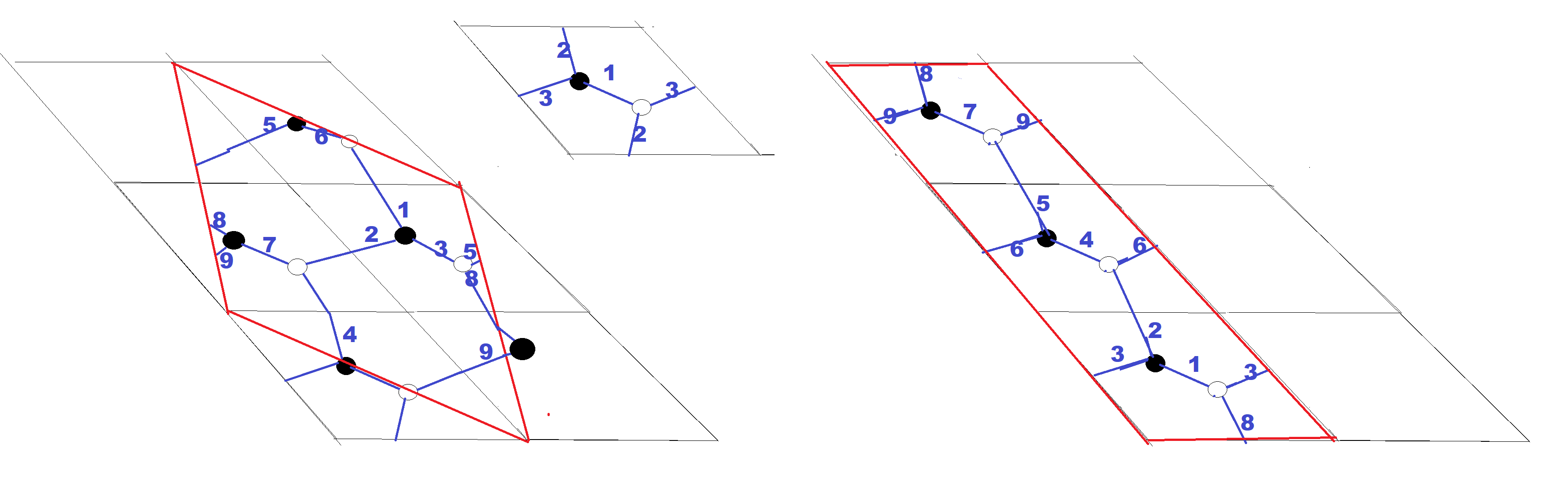}\end{center}  In the center the $3\adj$edges dessin is given by $x,y\mapsto (1,2,3)$. The Riemann surface is $\C/\Z[\zeta_3]$, with $j\adj$invariant equal to $0$ and has $\mathrm{End} = \Z[\zeta_3]$. The two others have $9$ edges and are defined by precomposing by degree $3$ isogenies. On the left, multiplication by $1-\zeta_3$ induces the dessin $\mathcal D_1$. On the right, the isogeny $\C/\Z+3\Z[\zeta_3]\fl \C/\Z[\zeta_3] $ induces $\mathcal D_2$.  The image of $\End(\mathscr V(\mathcal D_1))$ is $\Z[\zeta_3]$, the image of $\End(\mathscr V(\mathcal D_2))$ is $\Z+3\Z[\zeta_3]$.  The way the dessins are constructed is such that one is defined on an isomorphic elliptic curve and the other on an isogenous but non-isomorphic.
\end{exem}

\begin{exem}\

\begin{center} 
\includegraphics[scale=0.2]{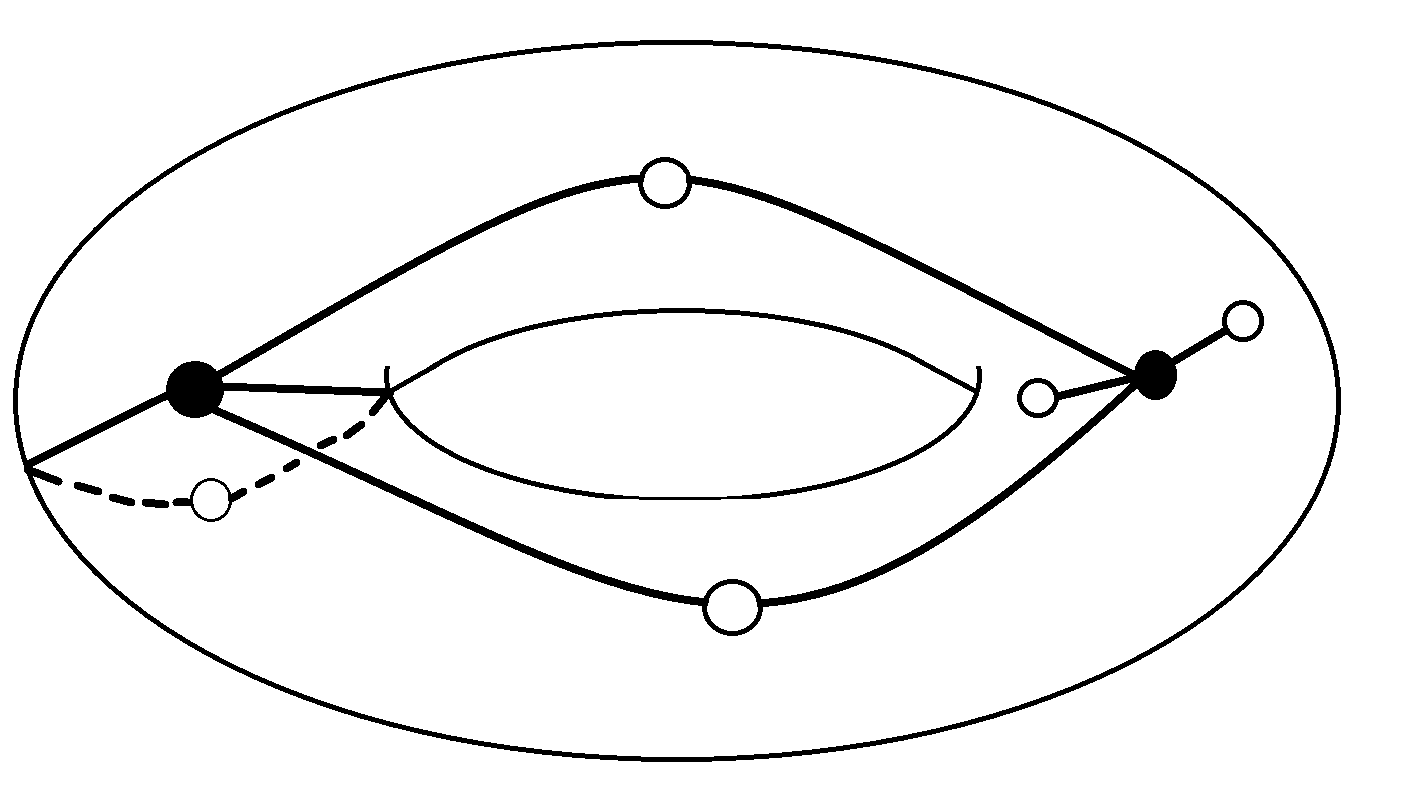}\end{center}

This example appears in \cite{dessindenfants} with explicit Belyi functions. A computation shows that a correspondence with a genus $2$ curve give rise to the ring $\Z[\sqrt{-2}]$.

As for $V$, it decomposes over $\Q$ as a sum of four irreducible representations $$ V = 1\oplus \chi \oplus V_2 \oplus V_4 $$ where $V_i$ has dimension $i$ and $V_4$ decomposes over $\Q(\sqrt{-2})$ as a sum $W\oplus W^*$.

\end{exem}

\begin{exem}\

\begin{center}\includegraphics[scale=0.2]{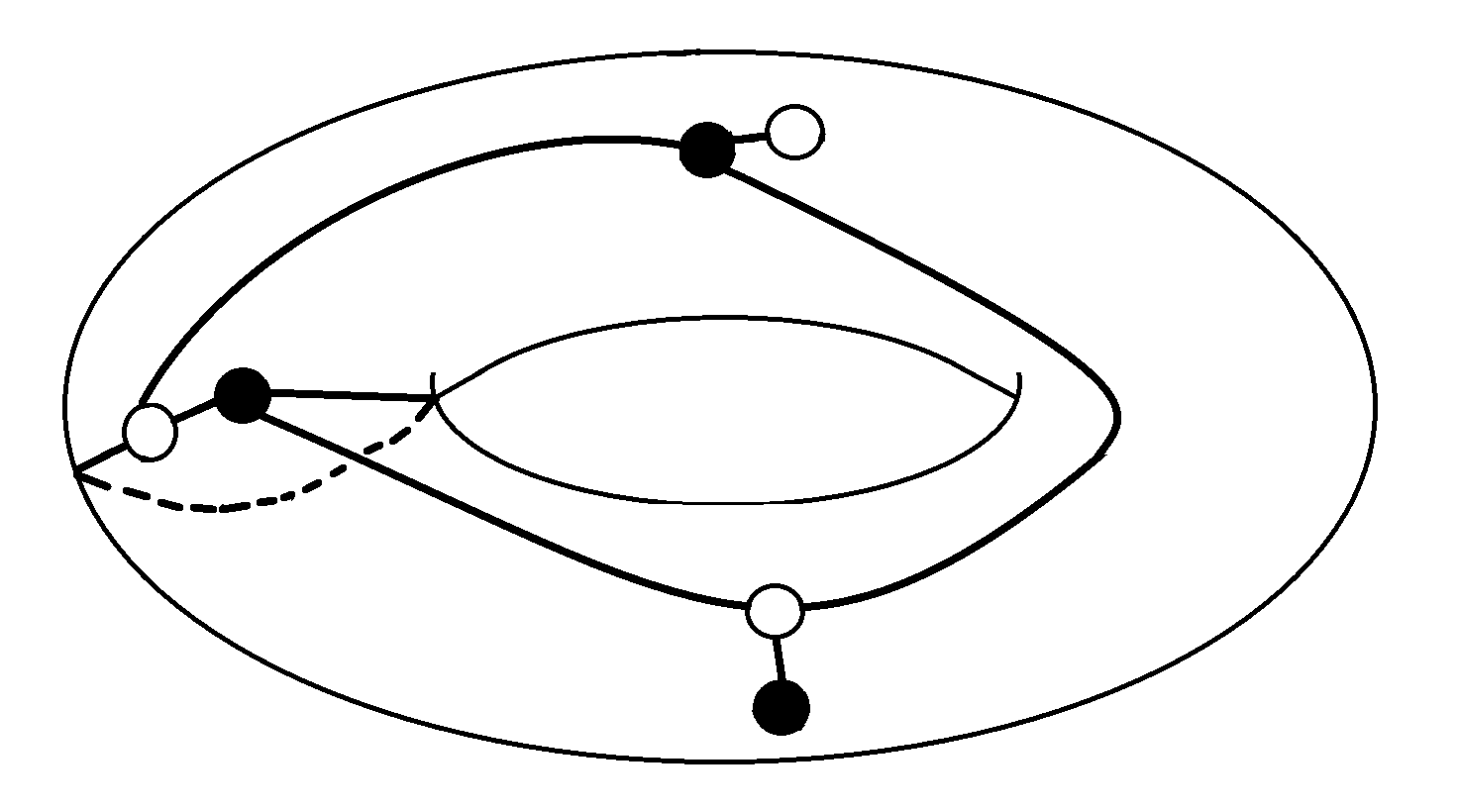}\end{center}

We find the CM ring $\Z[\frac{1+\sqrt{-7}}{2}]$ for this genus $1$ dessin. In this case $V$ decomposes over $\Q(\sqrt{-7})$ as a sum $1\oplus W\oplus W^*$.

\end{exem}

\begin{exem} \tywr The Klein quartic originates in a 1879 article \cite{klein} in which Felix Klein gave algebraic equations for the degree 168 orbifold-covering $$\Gamma(7)\backslash\demiplan \fl \PSL_2(\Z)\backslash\demiplan$$ where $\Gamma(7)$ is the subgroup of matrices that are trivial modulo $7$. This can be translated into a regular dessin $\mathcal D_{\cat{K}}$ for the monodromy group $G=\PSL_2(\F_7)$ with the two generators (as in \textbf{ex.1}) which correspond to the ramification happening around the orbifold points $[\sqrt{-1}]$ and $[\zeta_3]$. This gives a genus $3$ dessin $\mathcal D_{\cat{K}}$ at the top of the following diagram $$\xymatrix{\mathcal D_{\mathrm{K}} \ar[dr]_3\ar[d]_7\ar@/^1pc/[rdr]_{24} & &  \\ \mathcal Z\ar[rd] & \mathcal D_{\mathrm{ell}}\ar[r]\ar[d]& \mathcal D\ar[d]_7  \\ &  \mathcal D_{\Proj^1(\F_7)}  \ar[r]^8 & 1 } $$ where by definition: $1$ is the trivial dessin, $\mathcal D$ is one of the two dessins in \textbf{ex.1}, $\mathcal D_{\Proj^1(\F_7)}$ is the dessin induced by $G\agit \Proj^1(\F_7)$ and $$\mathcal D_{\cat{ell}} := \mathcal D_{\Proj^1(\F_7)}\mathcal D$$ which is a connected dessin because $7$ and $8$ are coprime, and has genus $1$ hence the notation.  Any elliptic curve $E$ associated to $\mathcal D_{\cat{ell}}$ is CM of order $\Z[\frac{1+\sqrt{-7}}{2}]$. Let us also compute $\mathscr V(\mathcal D_{\cat{ell}})$. Over $\Q$ the linear dessins decompose as $$ \mathscr V(\mathcal D_{\Proj^1(\F_7)}) \simeq 1 \oplus V_7$$ $$ \mathscr V(\mathcal D) \simeq 1 \oplus V_6 $$ so that we have $$1\oplus \mathscr V(\mathcal D_{\cat{ell}}) \simeq \mathscr V(\mathcal D_{\Proj^1(\F_7)}) \oplus \mathscr V(\mathcal D)  \oplus (V_7\otimes V_6) $$ We also have a representation $V_8$ such that $$ V_6\otimes V_7  \simeq (V_6 \oplus V_7 \oplus V_8)^2 $$ and finally since $\mathcal D_{\Proj^1(\F_7)}$ and $\mathcal D$ have genus $0$ we conclude that the decomposition of $V_6\otimes V_7$ implies the non-trivial decomposition of the Tate module, hence the result.
\end{exem}

\begin{exem} The LMFDB database catalogs a genus $1$ dessin 

\begin{center}\includegraphics[scale=0.2]{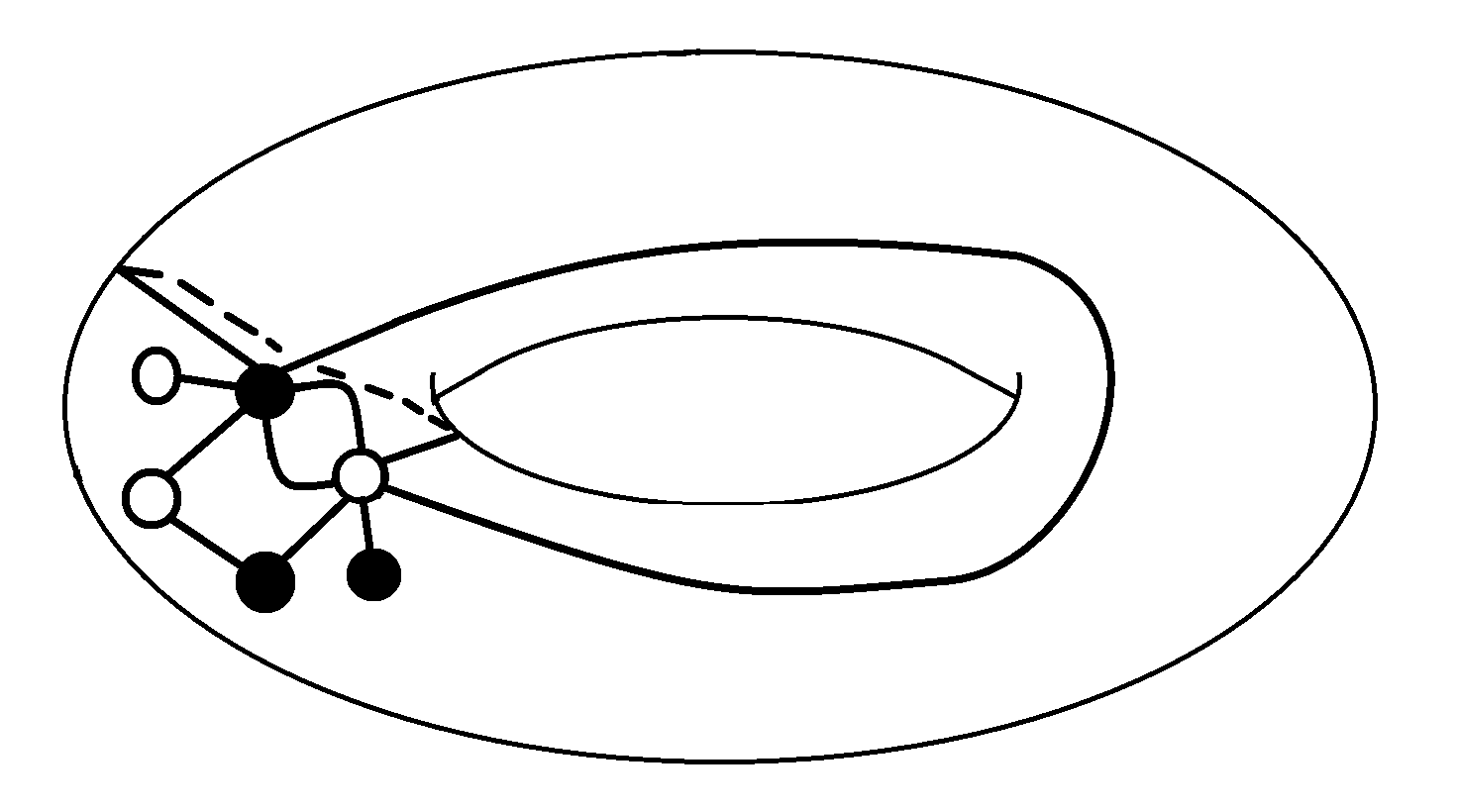}\end{center} 

equivalently given by the choice of permutations $$x\mapsto (1\ 8 \ 6\ 9\ 5\ 4)(3\ 7) \qquad   y \mapsto (1\ 5\ 9\ 3\ 2\ 4)(6\ 7)$$ such that $\End_{\Qb}(E) = \Z[\frac{1+\sqrt{-3}}{2}]$ but $$\mathrm{im}(\End_{F_2}(V)\lfl \End_{\Qb}(E)) = \Z$$ and $V$ is the sum of the trivial and an irreducible representation.
\end{exem}

{\footnotesize \bibliographystyle{plain}
\bibliography{references}}

\textbf{\underline{e-mail adress} : alloun AT imj-prg DOT fr}

\end{document}